\documentclass[12pt]{article}
\usepackage[
  top=2.5cm,
  bottom=3cm,
  left=2.5cm,
  right=2.5cm,
  centering
]{geometry}
\usepackage[utf8]{inputenc}
\usepackage[T1]{fontenc}
\usepackage{authblk}
\usepackage{lmodern}
\usepackage{amsmath,amssymb,amsthm,mathtools}
\usepackage{booktabs,array,tabularx}
\usepackage{enumitem}
\usepackage{microtype}
\usepackage{tikz}
\setlist{nosep}

\usepackage[
  colorlinks=true,
  linkcolor=blue,
  citecolor=blue,
  urlcolor=cyan,
  bookmarks=true,
  pdftitle={Maximal independent sets in k-connected graphs with a given matching number},
  pdfauthor={Wenke Zhou and Jianhua Tu}
]{hyperref}

\newtheorem{theorem}{Theorem}[section]
\newtheorem{lemma}[theorem]{Lemma}
\newtheorem{proposition}[theorem]{Proposition}

\newcommand{\mis}{\operatorname{mis}}

\newcommand{\M}{\mathcal M}

\newcommand{\F}{\mathcal{F}}
\newcommand{\Q}{\mathcal{Q}}
\newcommand{\dc}{\mathbin{\dot\cup}}

\begin{document}

\pagestyle{empty}

\begin{center}
    {\Large\bfseries
    Maximal independent sets in $k$-connected graphs\\
    with a given matching number\par}

    \vspace{5mm}

    \begingroup
    \renewcommand{\thefootnote}{\fnsymbol{footnote}}

    {\normalsize
    Wenke Zhou, Jianhua Tu\footnote[1]{Corresponding author.\\\indent \ \
    E-mail addresses: \href{mailto:Keke103117@163.com}{Keke103117@163.com} (W. Zhou),
    \href{mailto:tu@btbu.edu.cn}{tu@btbu.edu.cn} (J. Tu).}\par}
    \endgroup

    \vspace{3mm}

    {\small
    School of Mathematics and Statistics, Beijing Technology and Business University,\\
    Beijing 100048, P.R. China\par}
\end{center}

\begin{abstract}
An independent set in a graph is a set of pairwise nonadjacent vertices.
It is maximal if it is not properly contained in any other independent set.
We determine the maximum number of maximal independent sets in a
$k$-connected graph with matching number $t$ for $k\ge3$ and $t\ge3k+1$,
and characterize all extremal graphs. The maximum is
$3^{t-k}+3\cdot2^{t-k}+c_k$, where $c_3=0$, $c_4=3$, and for $k\ge5$,
$c_k$ is the maximum number of maximal independent sets in a graph of
order $k$. Every extremal graph $G$ has a vertex cut $A$ of size $k$ whose
deletion leaves $t-k$ disjoint triangles and at least one isolated vertex.
Three vertices of $A$ induce a triangle, and the edges joining
these three vertices to each triangle of $G-A$ form a perfect matching.
Every other vertex of $A$ is adjacent to every vertex of $G-A$.


\end{abstract}

\baselineskip=0.24in

\section{Introduction}

Let $G$ be a finite simple graph. A set of pairwise nonadjacent
vertices of $G$ is called an \emph{independent set}. An independent
set is \emph{maximal} if it is not properly contained in any other
independent set of $G$. We denote the family of maximal independent
sets of $G$ by $\M(G)$ and its cardinality by $\mis(G)$.
For convenience, we set $\mis(\varnothing)=1$, where $\varnothing$
denotes the graph of order zero.

The \emph{matching number} $\nu(G)$ is the maximum number of
pairwise disjoint edges in $G$. The \emph{vertex connectivity}
$\kappa(G)$ is the minimum number of vertices whose deletion
disconnects $G$ or leaves a single vertex. A graph $G$ is called
\emph{$k$-connected} if $\kappa(G)\ge k$.

For $X\subseteq V(G)$, let $G[X]$ denote the subgraph of $G$
induced by $X$, and let $G-X$ denote the graph obtained from $G$
by deleting the vertices of $X$. We write
\[
N_G(X)=\bigcup_{x\in X}N_G(x),
\]
where $N_G(x)$ denotes the neighborhood of $x$ in $G$.
For two vertex-disjoint graphs $G$ and $H$, we write $G\dc H$
for their disjoint union and $sH$ for the disjoint union of
$s$ copies of $H$.

How large can $\mis(G)$ be if $G$ has order $n$? This classical
problem was solved by Miller and Muller~\cite{Miller} and by Moon
and Moser~\cite{MoonMoser}. 

\begin{theorem}[Miller and Muller~\cite{Miller},
	Moon and Moser~\cite{MoonMoser}]\label{thm:MM}
	Let $G$ be a graph of order $n\ge3$. Then
	\[
	\mis(G)\le g(n):=
	\begin{cases}
		3^{n/3},&n\equiv0\pmod3,\\
		4\cdot3^{(n-4)/3},&n\equiv1\pmod3,\\
		2\cdot3^{(n-2)/3},&n\equiv2\pmod3.
	\end{cases}
	\]
	Equality holds precisely for
	\[
	\begin{cases}
		\frac n3K_3,
		&n\equiv0\pmod3,\\[1mm]
		K_4\dc\frac{n-4}{3}K_3
		\quad\text{or}\quad
		2K_2\dc\frac{n-4}{3}K_3,
		&n\equiv1\pmod3,\\[1mm]
		K_2\dc\frac{n-2}{3}K_3,
		&n\equiv2\pmod3.
	\end{cases}
	\]
\end{theorem}

Hujter and Tuza~\cite{HT} determined the maximum
for triangle-free graphs. Kahn and Park~\cite{KP} showed that graphs
with sufficiently many maximal independent sets contain a large
induced subgraph consisting of disjoint triangles. Palmer and
Patk\'os~\cite{PP} determined the exact maximum when the number of
triangles in such an induced subgraph is bounded.

By Theorem~\ref{thm:MM}, every extremal graph of order $n\ge5$
is disconnected. It is therefore natural to consider the
corresponding problem for connected graphs. F\"uredi~\cite{Furedi} and Griggs, Grinstead and
Guichard~\cite{Griggs} studied the problem for connected graphs.
For fixed $k$ and sufficiently large $n$, Liu~\cite{Liu} determined
the maximum for $k$-connected graphs of order $n$ and characterized
the extremal graphs.

The problem of determining the maximum number of maximal
independent sets in graphs with a given matching number also
arises in additive combinatorics. In their study of maximal
sum-free sets in finite Abelian groups, Balogh, Garcia, Liu
and Yang~\cite{Balogh} used a sharp upper bound on the number
of maximal independent sets in terms of the order and matching
number of a graph as a key ingredient in their proofs.

Hoang and Trung~\cite{Hoang} proved that
$\mis(G)\le3^{\nu(G)}$ for every graph $G$.
Shi, Tu and Wang~\cite{Shi} showed that equality holds if
and only if $G\cong tK_3\dc sK_1$, where $t=\nu(G)$ and
$s\ge0$. They also determined the maximum number of maximal
independent sets in connected graphs, triangle-free graphs
and connected triangle-free graphs with a given matching
number, and characterized all extremal graphs.

\begin{figure}[htbp]
\centering
\begin{tikzpicture}[
  font=\small, line width=0.65pt,
  dot/.style={circle,fill=black,inner sep=0pt,minimum size=4.4pt}]
  \node[dot,label=left:$u$] (u) at (0,-2.3) {};
  \foreach \x in {-2.6,-0.85,2.6}{
    \node[dot] (w) at (\x,-0.35) {};
    \draw (u)--(w);
    \node[dot] (a) at (\x,-4.05) {};
    \node[dot] (b) at (\x-0.48,-4.88) {};
    \node[dot] (c) at (\x+0.48,-4.88) {};
    \draw (u)--(a);
    \draw (a)--(b) (b)--(c) (c)--(a);
  }
  \node at (0.875,-0.35) {$\cdots$};
  \node at (0.875,-4.55) {$\cdots$};
  \node at (0,-5.62) {(a) $A=\{u\}$};

\begin{scope}[xshift=8cm]
	
	\node[dot,label=left:$u$] (u) at (-0.55,-2.3) {};
	\node[dot,label=right:$v$] (v) at (0.55,-2.3) {};
	\draw (u)--(v);
	
	\foreach \x in {-2.6,-0.85,2.6}{
		\node[dot] (w) at (\x,-0.35) {};
		\draw (u)--(w);
		\draw (v)--(w);
	}
	
	\node at (0.875,-0.35) {$\cdots$};
	
	\foreach \x in {-2.6,-0.85,2.6}{
		\node[dot] (a) at (\x-0.48,-4.05) {};
		\node[dot] (b) at (\x+0.48,-4.05) {};
		\node[dot] (c) at (\x,-4.88) {};
		
		\draw (a)--(b);
		\draw (b)--(c);
		\draw (c)--(a);
		
		\draw (u)--(a);
		\draw (v)--(b);
	}
	
	\node at (0.875,-4.45) {$\cdots$};
	
	\node at (0,-5.62) {(b) $A=\{u,v\}$};
	
\end{scope}
\end{tikzpicture}
\caption{Extremal graphs for (a) $k=1$ and (b) $k=2$.}
\label{fig:small-k}
\end{figure}
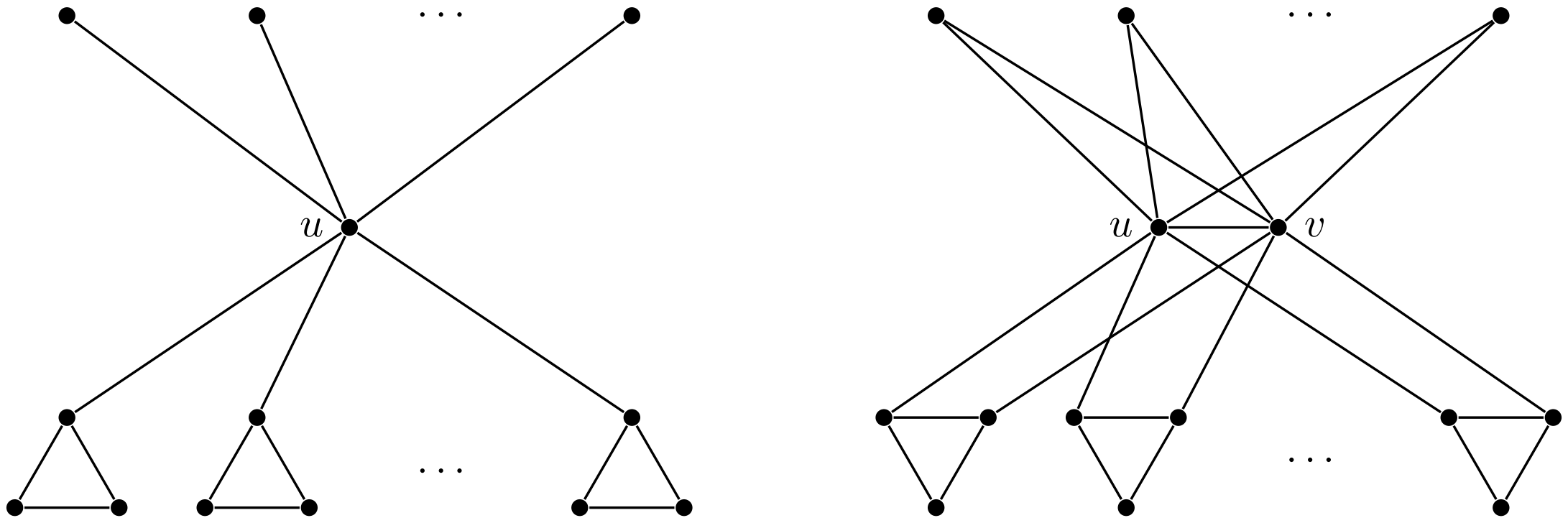

For integers $1\le k\le t$, let $f_k(t)$ be the maximum of $\mis(G)$ over all $k$-connected
graphs $G$ with $\nu(G)=t$. The results of Shi, Tu and Wang~\cite{Shi}
and Gu, Deng, Tian and Tu~\cite{Gu}, respectively, give
\[
 f_1(t)=3^{t-1}+2^{t-1}\quad(t\ge2),\qquad
 f_2(t)=3^{t-2}+2\cdot2^{t-2}\quad(t\ge5).
\]
The extremal graphs for $k=1$ with $t\ge3$ and for $k=2$
with $t\ge5$ are illustrated in Figure~\ref{fig:small-k}.
In each case, $A$ is a clique of order $k$ and
$G-A\cong(t-k)K_3\dc rK_1$ for some $r\ge1$.
In $G$, every isolated vertex of $G-A$ is adjacent to all vertices
of $A$, and the edges between $A$ and each triangle of $G-A$
form a matching of size $k$.

We extend these results to $k$-connected graphs for arbitrary $k\ge3$.
For $t\ge3k+1$, we determine $f_k(t)$ and characterize all extremal
graphs. Let $c_3=0$, $c_4=3$ and $c_k=g(k)$ for $k\ge5$.

\begin{theorem}\label{main}
Let $k\ge3$ and $t\ge3k+1$ be integers. If $G$ is a $k$-connected
graph with matching number $t$, then
\[
 \mis(G)\le 3^{t-k}+3\cdot2^{t-k}+c_k.
\]
Equality holds if and only if $G$ belongs to the family $\F_{k,t}$
described in Section~\ref{construction}.
\end{theorem}

In Section~\ref{construction}, we describe the extremal graphs and
show that they attain the bound in Theorem~\ref{main}.
In Section~\ref{reduction}, we prove that every extremal graph has
a vertex cut of size $k$ whose deletion leaves only triangles and
isolated vertices. In Section~\ref{finish}, we complete the proof
of Theorem~\ref{main}.

\section{The extremal graphs}\label{construction}

For $n\ge3$, let $\Q_n$ be the family of graphs of order $n$
attaining equality in Theorem~\ref{thm:MM}. We now describe the
family $\F_{k,t}$ in Theorem~\ref{main}.

Fix integers $k\ge3$ and $t\ge3k+1$, and put $q=t-k$.
Choose $Q\in\Q_k$ if $k\ne4$. For $k=4$, take $Q=K_3\dc K_1$.
Let $A=V(Q)$ and choose a triangle in $Q$ with vertex set
$P=\{p_1,p_2,p_3\}$. Put $R=A\setminus P$.
Note that $P$ may be the vertex set of a $K_3$ component of $Q$
or any three vertices of a $K_4$ component.

Let $r\ge1$ and start with the disjoint union of $Q$, $q$ triangles
$T_1,\ldots,T_q$ and $r$ isolated vertices. Denote the set of
these $r$ new vertices by $U$. Join every vertex of $U$
to every vertex of $A$. For each $i=1,\ldots,q$, join every vertex
of $R$ to every vertex of $T_i$, and add a perfect matching between
$P$ and $V(T_i)$. No other edges are added.

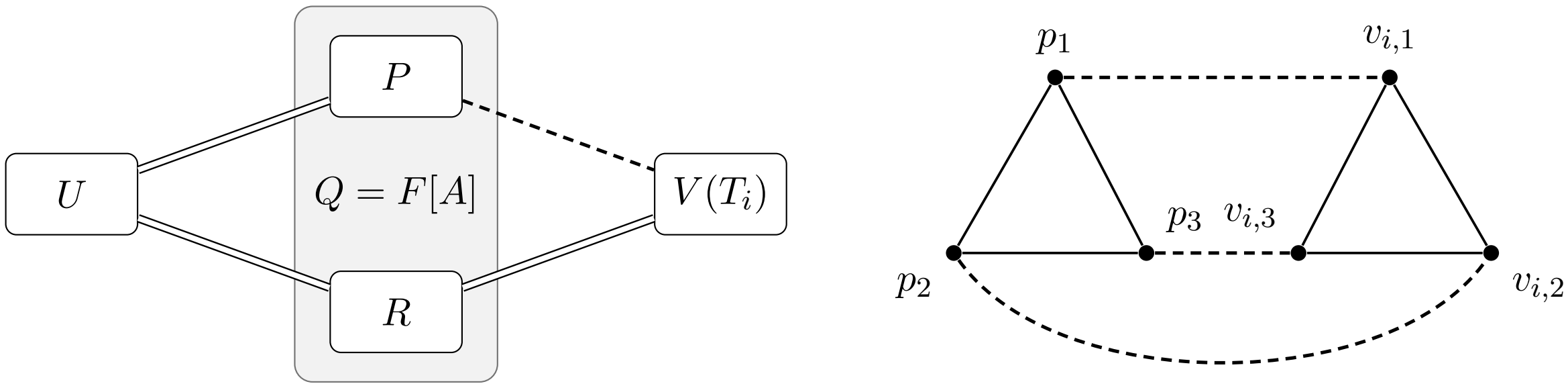
\begin{figure}[htbp]
	\centering
	\begin{tikzpicture}[
		font=\small,
		part/.style={
			draw,
			rounded corners=3pt,
			minimum width=13mm,
			minimum height=8mm,
			fill=white
		},
		joinall/.style={
			double,
			double distance=1.5pt,
			line width=.45pt
		},
		matching/.style={
			densely dashed,
			line width=.95pt
		},
		vertex/.style={
			circle,
			fill=black,
			inner sep=0pt,
			minimum size=4.4pt
		}
		]
		
		
		\draw[rounded corners=5pt,
		fill=black!5,
		draw=black!55]
		(-1,-1.85) rectangle (1,1.85);
		
		\node at (0,0) {$Q=F[A]$};
		
		\node[part] (P) at (0,1.16) {$P$};
		\node[part] (R) at (0,-1.16) {$R$};
		\node[part] (U) at (-3.2,0) {$U$};
		\node[part] (T) at (3.2,0) {$V(T_i)$};
		
		\draw[joinall] (U)--(P);
		\draw[joinall] (U)--(R);
		\draw[joinall] (R)--(T);
		
		\draw[matching] (P)--(T);
		
		\node at (0,-2.42)
		{(a) Edges added to $Q\dc qK_3\dc rK_1$};
		
	
	\begin{scope}[xshift=8.15cm]
		
		\node[vertex,label=above:$p_1$]
		(p1) at (-1.65,1.15) {};
		
		\node[vertex,label=below left:$p_2$]
		(p2) at (-2.65,-0.58) {};
		
		\node[vertex,label=above right:$p_3$]
		(p3) at (-0.75,-0.58) {};
		
		\node[vertex,label=above:$v_{i,1}$]
		(t1) at (1.65,1.15) {};
		
		\node[vertex,label=below right:$v_{i,2}$]
		(t2) at (2.65,-0.58) {};
		
		\node[vertex,label=above left:$v_{i,3}$]
		(t3) at (0.75,-0.58) {};
		
		\draw[line width=.7pt] (p1)--(p2);
		\draw[line width=.7pt] (p2)--(p3);
		\draw[line width=.7pt] (p3)--(p1);
		
		\draw[line width=.7pt] (t1)--(t2);
		\draw[line width=.7pt] (t2)--(t3);
		\draw[line width=.7pt] (t3)--(t1);
		
		\draw[matching] (p1)--(t1);
		\draw[matching] (p3)--(t3);
		\draw[matching] (p2)
		.. controls (-1.65,-2) and (1.65,-2) ..
		(t2);
		
		\node at (0,-2.42)
		{(b) $F[P\cup V(T_i)]$};
		
	\end{scope}
		
	\end{tikzpicture}
	
	\caption{The construction of $F\in\F_{k,t}$.
		In (a), a double line indicates all possible edges between the two
		sets. The dashed line represents the perfect matching shown in (b).
		The same construction applies to each $T_i$. For $k=3$, $R$ is empty.}
	\label{fig:Fkt}
	
\end{figure}

Let $F$ be the resulting graph. Label the vertices of $T_i$ so that
$v_{i,j}$ is matched to $p_j$ for $j=1,2,3$. Then
\begin{equation}\label{edges}
	\begin{aligned}
		N_F(u)&=A &&(u\in U),\\
		N_F(v_{i,j})\cap A&=R\cup\{p_j\}
		&&(1\le i\le q,\ 1\le j\le3).
	\end{aligned}
\end{equation}
Let $\F_{k,t}$ consist of all graphs obtained in this way and their
isomorphic copies. Figure~\ref{fig:Fkt} illustrates the construction.

\begin{proposition}\label{lower}
Every $F\in\F_{k,t}$ has vertex connectivity $k$, matching number $t$
and exactly $3^q+3\cdot2^q+c_k$ maximal independent sets.
\end{proposition}

\begin{proof}
	We first show that $\kappa(F)=k$. Since $F-A$ is disconnected,
	we have $\kappa(F)\le k$. To prove the reverse inequality, let
	$X\subseteq V(F)$ with $|X|<k$. Since $q\ge k$, there exists
	a triangle $T_i$ such that $V(T_i)\cap X=\varnothing$.
	Let $H$ be the component of $F-X$ containing $T_i$.
	Every vertex of $A\setminus X$ has a neighbor in $T_i$, and hence
	$A\setminus X\subseteq V(H)$. Since $A\setminus X\ne\varnothing$
	and every vertex of $U$ is adjacent to every vertex of $A$,
	we also have $U\setminus X\subseteq V(H)$.
	
	For each $1\le i\le q$, let $W=V(T_i)\setminus X$.
	Suppose that $W\ne\varnothing$ and put $s=|W|$.
	By~\eqref{edges},
	\[
	N_F(W)\cap A=R\cup\{p_j:v_{i,j}\in W\},
	\]
	and hence $|N_F(W)\cap A|=k-3+s$.
	If there were no edges between $W$ and $A\setminus X$, then
	$N_F(W)\cap A\subseteq X$. It would follow that
	\[
	|X|\ge |N_F(W)\cap A|+|V(T_i)\cap X|
	=(k-3+s)+(3-s)=k,
	\]
	a contradiction. Thus some vertex of $W$ has a neighbor in
	$A\setminus X$. Since $F[W]$ is complete, we have
	$W\subseteq V(H)$. Consequently, $F-X$ is connected, proving
	that $\kappa(F)=k$.
	
	We next show that $\nu(F)=t$. Since $|A|=k$ and
	$F-A\cong qK_3\dc rK_1$, we have
	\[
	\nu(F)\le |A|+\nu(F-A)=k+q=t.
	\]
	On the other hand, since $q\ge k$ and every vertex of $A$ has
	a neighbor in each $T_i$, we can match the $k$ vertices of $A$
	to vertices in $k$ distinct triangles. In each of these triangles,
	take the edge joining the two remaining vertices, and in each of
	the other $q-k$ triangles, take an arbitrary edge. Together these
	edges form a matching of size $k+q=t$. Thus $\nu(F)=t$.
	
	Finally, we count the maximal independent sets of $F$ according
	to their intersections with $A$. Let $I\in\M(F)$.
	
	If $I\cap A=\varnothing$, then the maximality of $I$ implies that
	$U\subseteq I$ and $|I\cap V(T_i)|=1$ for each $1\le i\le q$.
	Conversely, since $U\ne\varnothing$ and every vertex of $A$ is
	adjacent to every vertex of $U$, each such choice gives a maximal
	independent set of $F$. Hence there are $3^q$ such sets.
	
	If $\varnothing\ne I\cap A\subseteq P$, then $I\cap A=\{p_j\}$
	for some $j\in\{1,2,3\}$, since $Q[P]\cong K_3$.
	In this case, $I\cap U=\varnothing$ and $I$ contains exactly
	one of the two vertices in $V(T_i)\setminus\{v_{i,j}\}$ for
	each $1\le i\le q$. Conversely, every such choice gives a maximal
	independent set of $F$, since every vertex of $R$ has a neighbor
	in $I\setminus A$ and every vertex of
	$(P\setminus\{p_j\})\cup U$ is adjacent to $p_j$.
	Thus there are $3\cdot2^q$ such sets.
	
	If $I\cap R\ne\varnothing$, then $I\subseteq A$, since every
	vertex of $R$ is adjacent to every vertex of $F-A$.
	It follows that the maximal independent sets of $F$ meeting $R$
	are precisely the maximal independent sets of $Q$ meeting $R$.
	We distinguish three cases.
	
	If $k=3$, then $R=\varnothing$, and hence there are no such sets.
	If $k=4$, then $Q=K_3\dc K_1$, where the unique vertex of $R$
	is the isolated vertex of $Q$. Thus there are exactly three such
	sets. If $k\ge5$, then $Q\in\Q_k$ and the component of $Q$
	containing $P$ has order three or four. Hence $Q$ has at least
	one component contained entirely in $R$. Since every maximal
	independent set of $Q$ contains a vertex from each component
	of $Q$, every maximal independent set of $Q$ meets $R$.
	Therefore, the number of such sets is $\mis(Q)=g(k)$.
	
	Combining the above cases, we obtain
	\[
	\mis(F)=3^q+3\cdot2^q+c_k.\qedhere
	\]
\end{proof}


\section{A vertex cut of size \texorpdfstring{$k$}{k}}
\label{reduction}

Recall that every graph in $\F_{k,t}$ has a vertex cut of size $k$
whose deletion leaves $q=t-k$ triangles and at least one isolated
vertex. In this section we show that every extremal graph in
Theorem~\ref{main} has a vertex cut of size $k$ whose deletion
leaves $q$ triangles and possibly some isolated vertices.
We defer the proof that at least one isolated vertex remains
to Section~\ref{finish}.

By Proposition~\ref{lower}, there exists a graph in
$\F_{k,t}$ with $3^q+3\cdot2^q+c_k$ maximal independent sets.
Consequently, every extremal graph $G$ in Theorem~\ref{main} satisfies
\[
\mis(G)\ge 3^q+3\cdot2^q.
\]
We shall prove the existence of such a cut for every $k$-connected
graph with matching number $t$ satisfying this inequality.

Our main tool is the Gallai--Edmonds decomposition theorem.
We first recall some terminology from matching theory.
A vertex is \emph{saturated} by a matching if it is incident
with an edge of the matching. A matching is \emph{perfect}
if it saturates every vertex of the graph, and
\emph{near-perfect} if it saturates all but one vertex.
A graph $G$ is \emph{factor-critical} if $G-v$ has a perfect
matching for every $v\in V(G)$. 

\begin{theorem}[Gallai--Edmonds decomposition theorem~\cite{LP}]
	\label{thm:GE}
	Let $G$ be a graph. Let $D$ be the set of vertices $v$ of $G$
	for which some maximum matching of $G$ leaves $v$ unsaturated,
	and let
	\[
	A=N_G(D)\setminus D,\qquad
	C=V(G)\setminus(A\cup D).
	\]
	Then the following statements hold.
	\begin{enumerate}[label=\textup{(\roman*)},leftmargin=2em,
		itemsep=4pt]
		\item Every component of $G[D]$ is factor-critical.
		
		\item The graph $G[C]$ has a perfect matching.
		
		\item Every maximum matching of $G$ consists of a
		near-perfect matching in each component of $G[D]$,
		a perfect matching in $G[C]$, and edges matching all
		vertices of $A$ to vertices in distinct components
		of $G[D]$.
	\end{enumerate}
\end{theorem}

For the rest of this section, let $G$ be a $k$-connected graph
with matching number $t$, where $k\ge3$ and $t\ge3k+1$.
We now apply Theorem~\ref{thm:GE} to $G$.
Let $(D,A,C)$ be the Gallai--Edmonds decomposition of $G$,
and put
\[
a=|A|,\qquad d=\text{the number of components of }G[D].
\]
By the definition of $A$, there are no edges between $D$ and $C$.
Thus every component of $G-A$ is a component of either $G[D]$
or $G[C]$. In particular, each component of $G-A$ is either
factor-critical or has a perfect matching.

For each component $H$ of $G-A$, let $m_H=\nu(H)$.
It follows from Theorem~\ref{thm:GE} that
\[
|V(H)|=
\begin{cases}
	2m_H+1, &\text{if $H$ is a component of $G[D]$},\\
	2m_H,   &\text{if $H$ is a component of $G[C]$}.
\end{cases}
\]
Moreover, every maximum matching of $G$ contains exactly
$m_H$ edges in each component $H$ of $G-A$ and $a$ edges
between $A$ and $D$. Hence
\begin{equation}\label{matching}
	t=a+\sum_H m_H,\qquad |V(G)|-2t=d-a,
\end{equation}
where the sum runs over all components of $G-A$.
The second equality follows from the fact that a near-perfect
matching in each component of $G[D]$ leaves exactly one vertex
unsaturated, and the $a$ matching edges between $A$ and $D$
saturate $a$ of these vertices.

We are now ready to state the main result of this section.

\begin{proposition}\label{structure}
	Let $(D,A,C)$ be the Gallai--Edmonds decomposition of $G$.
	If $\mis(G)\ge3^q+3\cdot2^q$, then $|A|=k$ and
	\[
	G-A\cong qK_3\dc rK_1
	\]
	for some integer $r\ge0$.
\end{proposition}

To prove Proposition~\ref{structure}, we first estimate
$\mis(G)$ in terms of the components of $G-A$.
The following observation allows us to count maximal independent
sets according to their intersections with $A$.

For $S\subseteq A$, let
\[
\M_S=\{I\in\M(G):I\cap A=S\}.
\]
For each component $H$ of $G-A$, write
\[
N_H(S)=N_G(S)\cap V(H).
\]
Clearly, $\M_S=\varnothing$ if $S$ is not independent.
For an independent set $S\subseteq A$, consider any
$I\in\M_S$ and put $I_H=I\cap V(H)$.
Then $I_H$ is a maximal independent set of $H-N_H(S)$,
since any vertex that could be added to $I_H$ in $H-N_H(S)$
could also be added to $I$ in $G$.


Since $I$ is uniquely determined by $S$ and the sets $I_H$,
we obtain
\begin{equation}\label{product}
	|\M_S|\le\prod_H\mis(H-N_H(S)),
\end{equation}
where the product runs over all components of $G-A$.
Consequently,
\begin{equation}\label{sum-product}
	\mis(G)=\sum_{S\subseteq A}|\M_S|
	\le\sum_{S\subseteq A}\prod_H\mis(H-N_H(S)).
\end{equation}

We next establish upper bounds on the factors in
\eqref{product}. In particular, we shall see that among the
nontrivial components of $G-A$, only a triangle can have
$3^{m_H}$ maximal independent sets.

\begin{lemma}\label{local}
	Let $H$ be a component of $G-A$ with $m=\nu(H)\ge1$.
	Then
	\[
	\mis(H)\le
	\begin{cases}
		2^m, &\text{if $H$ has a perfect matching},\\
		3\cdot2^{m-1}, &\text{if $H$ is factor-critical}.
	\end{cases}
	\]
	In particular, $\mis(H)\le3^m$, and if $H\not\cong K_3$,
	then
	\[
	\mis(H)\le\frac23\,3^m.
	\]
	Moreover, for every nonempty set $X\subseteq V(H)$,
	$
	\mis(H-X)\le2^m.
	$
\end{lemma}

\begin{proof}
	By a theorem of Gu et al.~\cite{Gu}, if $J$ is a graph of
	order $n$ with matching number $m$, where $2m\le n\le3m$,
	then
	\[
	\mis(J)\le3^{n-2m}2^{3m-n}.
	\]
	If $H$ has a perfect matching, then $|V(H)|=2m$.
	Thus
	$
	\mis(H)\le2^m.
	$
	If $H$ is factor-critical, then $|V(H)|=2m+1$.
	Since $2m+1\le3m$ for $m\ge1$, we have
	$
	\mis(H)\le3\cdot2^{m-1}.
	$
	
	It follows immediately that $\mis(H)\le3^m$.
	Furthermore, if $H$ is factor-critical and $m=1$, then $H\cong K_3$.
	Therefore, if $H\not\cong K_3$, then
	\[
	\frac{\mis(H)}{3^m}\le
	\begin{cases}
		(2/3)^m, &\text{if $H$ has a perfect matching},\\
		(2/3)^{m-1}, &\text{if $H$ is factor-critical and $m\ge2$}.
	\end{cases}
	\]
	In either case, $\mis(H)\le\frac23\,3^m$.
	
	It remains to prove the last inequality.
	Recall that if $J$ is an induced subgraph of a graph $L$,
	then $\mis(J)\le\mis(L)$. Indeed, every maximal independent
	set of $J$ can be extended to a maximal independent set of $L$,
	and distinct maximal independent sets of $J$ have distinct
	extensions.
	
	Let $\varnothing\ne X\subseteq V(H)$.
	If $H$ has a perfect matching, then
	\[
	\mis(H-X)\le\mis(H)\le2^m.
	\]
	If $H$ is factor-critical, choose $v\in X$.
	Since $H-v$ has a perfect matching of size $m$ and $H-X$
	is an induced subgraph of $H-v$, we have
	\[
	\mis(H-X)\le\mis(H-v)\le2^m.\qedhere
	\]
\end{proof}

We next use the $k$-connectivity of $G$ to show that if
$A\ne\varnothing$, then every component of $G-A$ has at
least $k$ neighbors in $A$.

Suppose that $A\ne\varnothing$.
By the definition of $A$, we have $D\ne\varnothing$.
Thus $G$ has no perfect matching, and it follows
from~\eqref{matching} that
\[
d-a=|V(G)|-2t\ge1.
\]
In particular, $d\ge a+1\ge2$, so $G-A$ has at least
two components.

For each component $H$ of $G-A$, let
\[
B_H=N_G(V(H))\cap A.
\]
Since every neighbor of $H$ outside $H$ belongs to $B_H$,
deleting $B_H$ separates $H$ from the other components of
$G-A$. Thus $B_H$ is a vertex cut of $G$.
By the $k$-connectivity of $G$,
\begin{equation}\label{cut}
	a\ge |B_H|\ge k.
\end{equation}

Combining~\eqref{cut} with Lemma~\ref{local}, we obtain
the following upper bound on $\mis(G)$ in terms of $a$,
$k$ and $t$.

\begin{lemma}\label{sum}
	If $A\ne\varnothing$, then
	\[
	\mis(G)\le 2^{a-k}3^{t-a}+(2^k-1)2^{t-k}.
	\]
\end{lemma}

\begin{proof}
Let $\mathcal H$ be the family of nontrivial components of $G-A$.
Recall that $m_H=\nu(H)$ for each $H\in\mathcal H$. Put
\[
b=\sum_{H\in\mathcal H}m_H=t-a.
\]
Let $S\subseteq A$. An isolated vertex of $G-A$ contributes a
factor of one to the product in~\eqref{product}, whether or not
it belongs to $N_G(S)$. For each $H\in\mathcal H$, we have
$N_H(S)\ne\varnothing$ if and only if $S\cap B_H\ne\varnothing$.
	By Lemma~\ref{local},
	\[
	\mis(H-N_H(S))\le
	\begin{cases}
		3^{m_H}, &\text{if } S\cap B_H=\varnothing,\\
		2^{m_H}, &\text{if } S\cap B_H\ne\varnothing.
	\end{cases}
	\]
	Define
	\[
	\varepsilon_H(S)=
	\begin{cases}
		1, &\text{if } S\cap B_H=\varnothing,\\
		0, &\text{if } S\cap B_H\ne\varnothing.
	\end{cases}
	\]
	It follows from~\eqref{product} that
	\begin{equation}\label{product-epsilon}
		|\M_S|\le\prod_{H\in\mathcal H}
		\left(2^{m_H}+
		(3^{m_H}-2^{m_H})\varepsilon_H(S)\right).
	\end{equation}
	
We now expand the product on the right-hand side of
\eqref{product-epsilon}. Each term in the expansion is obtained
by choosing the second term from the factors corresponding to
a subfamily $\mathcal J\subseteq\mathcal H$ and the first term
from all the remaining factors. Thus each term is of the form
\[
c_{\mathcal J}\prod_{H\in\mathcal J}\varepsilon_H(S),
\]
where
\[
c_{\mathcal J}=
\left(\prod_{H\in\mathcal H\setminus\mathcal J}2^{m_H}\right)
\left(\prod_{H\in\mathcal J}(3^{m_H}-2^{m_H})\right).
\]
Here and throughout, an empty product is taken to be one.

Summing~\eqref{product-epsilon} over all subsets $S$ of $A$,
expanding the product and interchanging the order of summation,
we obtain
\begin{equation}\label{sum-expansion}
	\begin{aligned}
		\mis(G)
		&=\sum_{S\subseteq A}|\M_S|\\
		&\le\sum_{S\subseteq A}
		\prod_{H\in\mathcal H}
		\left(2^{m_H}+(3^{m_H}-2^{m_H})
		\varepsilon_H(S)\right)\\
		&=\sum_{S\subseteq A}
		\sum_{\mathcal J\subseteq\mathcal H}
		c_{\mathcal J}\prod_{H\in\mathcal J}\varepsilon_H(S)\\
		&=\sum_{\mathcal J\subseteq\mathcal H}
		c_{\mathcal J}
		\sum_{S\subseteq A}
		\prod_{H\in\mathcal J}\varepsilon_H(S).
	\end{aligned}
\end{equation}

We first estimate the inner sum in~\eqref{sum-expansion}
for each $\mathcal J\subseteq\mathcal H$.

If $\mathcal J=\varnothing$, then
\[
\sum_{S\subseteq A}
\prod_{H\in\mathcal J}\varepsilon_H(S)
=\sum_{S\subseteq A}1=2^a.
\]

If $\mathcal J\ne\varnothing$, then by the definition of
$\varepsilon_H(S)$,
\[
\prod_{H\in\mathcal J}\varepsilon_H(S)=1
\quad\text{if and only if}\quad
S\cap\biggl(\bigcup_{H\in\mathcal J}B_H\biggr)
=\varnothing.
\]
Thus the inner sum in~\eqref{sum-expansion} is precisely the
number of subsets of
$A\setminus\bigcup_{H\in\mathcal J}B_H$.
Since $|B_H|\ge k$ for every $H\in\mathcal H$
by~\eqref{cut}, we have
\[
\sum_{S\subseteq A}
\prod_{H\in\mathcal J}\varepsilon_H(S)
=2^{a-\left|\bigcup_{H\in\mathcal J}B_H\right|}
\le2^{a-k}.
\]

We next compute the sum of the coefficients $c_{\mathcal J}$.
By the definition of $c_{\mathcal J}$,
\[
c_{\varnothing}
=\prod_{H\in\mathcal H}2^{m_H}=2^b
\]
and
\[
\sum_{\mathcal J\subseteq\mathcal H}c_{\mathcal J}
=\prod_{H\in\mathcal H}
\left(2^{m_H}+(3^{m_H}-2^{m_H})\right)
=3^b.
\]
Consequently,
\[
\sum_{\varnothing\ne\mathcal J\subseteq\mathcal H}
c_{\mathcal J}
=3^b-c_{\varnothing}=3^b-2^b.
\]

Since $c_{\mathcal J}\ge0$ for every
$\mathcal J\subseteq\mathcal H$, it follows
from~\eqref{sum-expansion} and the above estimates that
\begin{align*}
	\mis(G)
	&\le 2^a c_{\varnothing}
	+2^{a-k}\sum_{\varnothing\ne\mathcal J\subseteq\mathcal H}
	c_{\mathcal J}\\
	&=2^a2^b+2^{a-k}(3^b-2^b)\\
	&=2^{a-k}3^b+(2^a-2^{a-k})2^b\\
	&=2^{a-k}3^{t-a}+(2^k-1)2^{t-k},
\end{align*}
where the last equality follows from $a+b=t$.
\end{proof}

We are now in a position to prove Proposition~\ref{structure}.
We first show that $|A|=k$ and then prove that every
nontrivial component of $G-A$ is a triangle.

\begin{proof}[Proof of Proposition~\ref{structure}]
	We first establish the following numerical inequality, which
	will be used several times in the proof:
	\begin{equation}\label{num}
		\left(\frac32\right)^q>3(2^k-4).
	\end{equation}
	Since $q\ge2k+1$, it suffices to consider $q=2k+1$.
	For $k=3,4,5$, respectively, we have
	\[
	\left(\frac32\right)^7>12,\qquad
	\left(\frac32\right)^9>36,\qquad
	\left(\frac32\right)^{11}>84.
	\]
	For $k\ge6$,
	\[
	\frac{(3/2)^{2k+1}}{3\cdot2^k}
	=\frac12\left(\frac98\right)^k
	\ge\frac12\left(\frac98\right)^6>1.
	\]
	This proves~\eqref{num}. Multiplying both sides of
	\eqref{num} by $2^q/3$ and rearranging, we obtain
	\begin{equation}\label{loss}
		\frac23\,3^q+(2^k-1)2^q<3^q+3\cdot2^q.
	\end{equation}
	
We first show that $a=k$. Suppose that $A=\varnothing$.
	Since $G$ is connected and there are no edges between $D$
	and $C$, either $V(G)=D$ or $V(G)=C$.
	Thus $G$ is either factor-critical or has a perfect matching.
	By Lemma~\ref{local},
	\[
	\mis(G)\le3\cdot2^{t-1}
	=3\cdot2^{k-1}2^q<3^q+3\cdot2^q,
	\]
	where the last inequality follows from~\eqref{num} and
	\[
	3\cdot2^{k-1}-3<3(2^k-4)
	\]
	for $k\ge3$. This contradicts the hypothesis.
	
	Hence $A\ne\varnothing$, and $a\ge k$ by~\eqref{cut}.
	If $a\ge k+1$, then Lemma~\ref{sum} gives
	\begin{align*}
		\mis(G)
		&\le2^{a-k}3^{t-a}+(2^k-1)2^{t-k}\\
		&=\left(\frac23\right)^{a-k}3^q+(2^k-1)2^q\\
		&\le\frac23\,3^q+(2^k-1)2^q\\
		&<3^q+3\cdot2^q,
	\end{align*}
	where the last inequality follows from~\eqref{loss}.
	This is again a contradiction. Therefore $a=k$.
	
We next show that every nontrivial component of $G-A$ is a triangle. Since $a=k$, it follows from~\eqref{cut} that $B_H=A$
	for every component $H$ of $G-A$. In other words, every
	vertex of $A$ has a neighbor in each component of $G-A$.
	Moreover, by~\eqref{matching},
	\[
	\sum_H m_H=t-k=q.
	\]
	
	For every nonempty set $S\subseteq A$, we have
	$N_H(S)\ne\varnothing$ for each component $H$ of $G-A$.
	Thus, by~\eqref{product} and Lemma~\ref{local},
	\begin{equation}\label{nonempty-S}
		|\M_S|
		\le\prod_H\mis(H-N_H(S))
		\le\prod_H2^{m_H}
		=2^q.
	\end{equation}
	
	Suppose to the contrary that $G-A$ has a nontrivial component
	$H_0$ that is not a triangle. By Lemma~\ref{local},
	\[
	\mis(H_0)\le\frac23\,3^{m_{H_0}}.
	\]
	Consequently,
	\begin{align*}
		|\M_{\varnothing}|
		\le\prod_H\mis(H)
		=\mis(H_0)\prod_{H\ne H_0}\mis(H)
		\le\frac23\,3^{m_{H_0}}
		\prod_{H\ne H_0}3^{m_H}
		=\frac23\,3^q.
	\end{align*}
	Combining this inequality with~\eqref{nonempty-S} and
	\eqref{loss}, we obtain
	\begin{align*}
		\mis(G)
		=|\M_{\varnothing}|
		+\sum_{\varnothing\ne S\subseteq A}|\M_S|
		\le\frac23\,3^q+(2^k-1)2^q
		<3^q+3\cdot2^q,
	\end{align*}
	a contradiction.
	
	Therefore, every nontrivial component of $G-A$ is a triangle.
	Since each triangle has matching number one and
	$\sum_Hm_H=q$, we conclude that
	\[
	G-A\cong qK_3\dc rK_1
	\]
	for some integer $r\ge0$. This completes the proof.
\end{proof}


\section{Proof of Theorem~\ref{main}}\label{finish}

Let $G$ be a $k$-connected graph with matching number $t$,
where $k\ge3$ and $t\ge3k+1$, and put $q=t-k$.
By Proposition~\ref{lower}, it suffices to consider the case
\[
\mis(G)\ge3^q+3\cdot2^q+c_k.
\]
Let $(D,A,C)$ be the Gallai--Edmonds decomposition of $G$.
By Proposition~\ref{structure}, $|A|=k$ and
\[
G-A\cong qK_3\dc rK_1
\]
for some integer $r\ge0$. Denote the $q$ triangles of $G-A$
by $T_1,\ldots,T_q$ and the set of its $r$ isolated vertices
by $U$. By~\eqref{cut}, every vertex of $U$ has neighborhood
$A$, and every vertex of $A$ has a neighbor in each $T_i$.

For $S\subseteq A$ and $1\le i\le q$, write
$N_i(S)=N_G(S)\cap V(T_i)$.
If $S\ne\varnothing$ and $N_i(S)\ne V(T_i)$, then
$(A\setminus S)\cup N_i(S)$ separates $S$ from
$V(T_i)\setminus N_i(S)$. Since $G$ is $k$-connected, we have
\[
k\le |A\setminus S|+|N_i(S)|=k-|S|+|N_i(S)|.
\]
It follows that
\begin{equation}\label{expand}
	|N_i(S)|\ge\min\{|S|,3\}
	\qquad(S\subseteq A,\ 1\le i\le q).
\end{equation}
In particular, any two vertices of $A$ having exactly one
neighbor each in $T_i$ must have distinct neighbors in $T_i$.
Thus at most three vertices of $A$ have exactly one neighbor
in $T_i$. We next show that there exist three vertices of $A$
each having exactly one neighbor in every $T_i$.

\begin{lemma}\label{triple}
There is a set $P=\{p_1,p_2,p_3\}\subseteq A$ such that the edges
between $P$ and each $T_i$ form a perfect matching. Every vertex
of $A\setminus P$ is adjacent to every vertex of each $T_i$.
\end{lemma}

\begin{proof}
For $x\in A$, let $n_x$ be the number of triangles $T_i$ in which
$x$ has exactly one neighbor. By~\eqref{expand}, each triangle is
counted at most three times, so
\[
 0\le n_x\le q,\qquad \sum_{x\in A}n_x\le3q.
\]
We estimate $|\M_S|$ according to the size of $S$. For
$S=\varnothing$, each triangle contributes three choices and all
vertices of $U$ must be included. Hence $|\M_{\varnothing}|\le3^q$.
For $S=\{x\}$, deleting the neighbors of $x$ from $T_i$ leaves
a copy of $K_2$ if $x$ has exactly one neighbor there, and at most
one vertex otherwise. The corresponding numbers of maximal independent
sets are two and one, respectively. Thus $|\M_{\{x\}}|\le2^{n_x}$.

If $|S|\ge2$, then $T_i-N_i(S)$ has at most one vertex
by~\eqref{expand}, so it has a unique maximal independent set.
Consequently, $|\M_S|\le1$ for each of the $2^k-k-1$ such subsets.
Combining these estimates, we obtain
\begin{equation}\label{count}
 \mis(G)\le3^q+\sum_{x\in A}2^{n_x}+2^k-k-1.
\end{equation}

Put $P=\{x\in A:n_x=q\}$ and $h=|P|$. Since $\sum_x n_x\le3q$,
we have $h\le3$. Suppose that $h\le2$. Then
\[
 n_x\le q-1\quad(x\in A\setminus P),\qquad
 \sum_{x\in A\setminus P}n_x\le(3-h)q.
\]
To bound the sum in~\eqref{count}, we use the convexity of
$u\mapsto 2^u$. For $0\le u\le q-1$, we have
\[
 2^u\le\left(1-\frac{u}{q-1}\right)+\frac{u}{q-1}2^{q-1}
 =1+\frac{2^{q-1}-1}{q-1}u.
\]
Applying this inequality to $n_x$ for $x\in A\setminus P$ gives
\begin{align*}
 \sum_{x\in A}2^{n_x}
 &\le h2^q+k-h+\frac{2^{q-1}-1}{q-1}(3-h)q\\
 &\le k+\left(h+\frac34(3-h)\right)2^q
 \le k+\frac{11}{4}\,2^q,
\end{align*}
where we used $q/(q-1)\le3/2$ and
$h+\tfrac34(3-h)=(9+h)/4\le11/4$. By~\eqref{count},
\[
\mis(G)\le3^q+\tfrac{11}{4}\,2^q+2^k-1
<3^q+3\cdot2^q,
\]
where the last inequality follows from $q\ge2k+1>k+2$.
This contradiction proves that $h=3$.

Label the vertices of $P$ as $p_1,p_2,p_3$. Their unique neighbors
in each $T_i$ are distinct by~\eqref{expand}. Denote them by
$v_{i,1},v_{i,2},v_{i,3}$, respectively. If some $y\in A\setminus P$
were not adjacent to $v_{i,1}$, then
\[
 N_i(\{y,p_2,p_3\})=\{v_{i,2},v_{i,3}\},
\]
contrary to~\eqref{expand}. The same argument applies to $v_{i,2}$
and $v_{i,3}$, proving the assertion.
\end{proof}

\begin{proof}[Proof of Theorem~\ref{main}]
	By Proposition~\ref{lower}, it suffices to prove the upper bound
	and the necessity of the equality conditions.
	Let $P=\{p_1,p_2,p_3\}$ be the set given by
	Lemma~\ref{triple}, and put $R=A\setminus P$ and $Q=G[A]$.
	By Lemma~\ref{triple}, we may label the vertices of each $T_i$
	as $v_{i,1},v_{i,2},v_{i,3}$ so that
	\[
	N_G(v_{i,j})\cap A=R\cup\{p_j\}
	\qquad(1\le i\le q,\ 1\le j\le3).
	\]
	We now count the maximal independent sets of $G$ to establish
	the upper bound and determine when equality holds.
	We distinguish two cases according to whether $U$ is empty.
	
	\medskip
	\noindent Case 1. $r\ge1$.
	
	Since every vertex of $U$ has neighborhood $A$, the maximal
	independent sets of $G$ disjoint from $A$ consist of all
	vertices of $U$ and exactly one vertex of each $T_i$.
	Hence there are exactly $3^q$ such sets.
	
	We next count the maximal independent sets $I$ of $G$ satisfying
	$\varnothing\ne I\cap A\subseteq P$. Let $e$ be the number
	of nonadjacent pairs of vertices in $P$.
	
If $I\cap A=\{p_j\}$, then $I$ contains no vertex of $U$ and
exactly one of the two vertices in $V(T_i)\setminus\{v_{i,j}\}$
for each $1\le i\le q$. Let $J$ be any of the $2^q$ independent
sets obtained by adjoining the chosen vertices to $\{p_j\}$.
Every vertex outside $J\cup P$ has a neighbor in $J$. Hence $J$
is maximal if and only if each vertex of $P\setminus\{p_j\}$
has a neighbor in $J$.

For each $p_\ell\in P\setminus\{p_j\}$ nonadjacent to $p_j$,
let $h$ be the remaining index in $\{1,2,3\}$. Then $p_\ell$
has a neighbor in $J$ if and only if $v_{i,\ell}\in J$ for some $i$.
Thus the unique choice for which $p_\ell$ has no neighbor in $J$ is
\[
 J=\{p_j\}\cup\{v_{i,h}:1\le i\le q\}.
\]
For fixed $j$, distinct nonneighbors of $p_j$ in $P\setminus\{p_j\}$
give distinct excluded sets. Since each nonadjacent pair in $P$
is counted twice, we obtain
\[
\sum_{j=1}^3|\M_{\{p_j\}}|=3\cdot2^q-2e.
\]
	
	If $I\cap A=\{p_j,p_\ell\}$, then $p_jp_\ell\notin E(Q)$ and
	\[
	I=\{p_j,p_\ell\}\cup\{v_{i,h}:1\le i\le q\},
	\]
	where $\{j,\ell,h\}=\{1,2,3\}$.
	Conversely, for each nonadjacent pair $p_j,p_\ell$ in $P$, the
	displayed set is maximal since $p_h$ and all vertices of $R$
	are adjacent to $v_{1,h}$, and each vertex of $U$ is adjacent
	to $p_j$. This gives exactly $e$ sets.
	Finally, $I\cap A=P$ requires $e=3$. In this case the only
	candidate is $P$ itself, which is maximal if and only if every
	vertex of $R$ has a neighbor in $P$. Consequently, the number of maximal independent
	sets $I$ satisfying $\varnothing\ne I\cap A\subseteq P$ is at most
	\[
	3\cdot2^q-2e+e+\mathbf{1}_{\{e=3\}}
	\le3\cdot2^q,
	\]
	with equality if and only if $e=0$, that is, $Q[P]\cong K_3$.
	
	Finally, since every vertex of $R$ is adjacent to every vertex
	outside $A$, the maximal independent sets of $G$ meeting $R$
	are precisely the maximal independent sets of $Q$ meeting $R$.
	Let $N_R$ denote their number.
	
	If $k=3$, then $R=\varnothing$ and $N_R=0=c_3$.
	If $k=4$, write $R=\{x\}$ and $N_Q[x]=N_Q(x)\cup\{x\}$.
	Deleting $x$ gives a bijection between the maximal independent
	sets of $Q$ containing $x$ and those of $Q-N_Q[x]$. Thus
	\[
	N_R=\mis(Q-N_Q[x])\le3=c_4,
	\]
	where equality holds if and only if $Q-N_Q[x]\cong K_3$,
	or equivalently, $x$ is isolated in $Q$ and $Q[P]\cong K_3$.
	If $k\ge5$, then by Theorem~\ref{thm:MM},
	\[
	N_R\le\mis(Q)\le g(k)=c_k,
	\]
	where equality throughout implies that $Q\in\Q_k$.
	
	Combining the above estimates, we obtain
	\[
	\mis(G)\le3^q+3\cdot2^q+c_k.
	\]
	If equality holds, then $Q[P]\cong K_3$ and
	\[
	Q\in\Q_k\quad\text{if }k\ne4,\qquad
	Q\cong K_3\dc K_1\quad\text{if }k=4.
	\]
	It follows that $G\in\F_{k,t}$.
	
	\medskip
	\noindent Case 2. $r=0$.
	
	Let $G'$ be the graph obtained from $G$ by adding a new vertex
	$u$ with $N_{G'}(u)=A$.
	Clearly, the maximal independent sets of $G$ meeting $A$
	are precisely the maximal independent sets of $G'$ meeting $A$.
	
	On the other hand, $G'$ has exactly $3^q$ maximal independent
	sets disjoint from $A$, whereas $G$ has fewer than $3^q$
	such sets. Indeed, the independent set
	\[
	\{v_{i,1}:1\le i\le q\}
	\]
	is not maximal in $G$, since neither $p_2$ nor $p_3$ has
	a neighbor in this set. Since $G'-A$ consists of the same $q$
	triangles and the isolated vertex $u$, and the edges between
	$A$ and the triangles are unchanged, the counting argument
	in Case 1 applies to $G'$ with $U=\{u\}$. Hence
	\[
	\mis(G)<\mis(G')\le3^q+3\cdot2^q+c_k.
	\]
	This contradicts our assumption on $\mis(G)$, so $r\ge1$.
	
	The converse follows from Proposition~\ref{lower}.
	This completes the proof.
\end{proof}

\section*{Acknowledgments}
\noindent This work was supported by the National Natural Science Foundation of China (Grant No. 12671397).

\section*{Declaration on the use of generative AI}
\noindent The authors used ChatGPT to assist in discussing proof strategies, checking proofs, and improving the exposition. The authors take full responsibility for the mathematical arguments, results, and conclusions, all of which were carefully reviewed and verified by them.

\section*{Data Availability}
\noindent Data sharing is not applicable to this paper as no datasets were generated or analyzed during the current study.

\section*{Conflict of interest}
\noindent The authors declare that they have no conflicts of interest.


\begin{thebibliography}{99}
\setlength{\itemsep}{3pt}
\bibitem{Balogh}
J. Balogh, R.I. Garcia, H. Liu, N. Yang,
Infinitely many groups exhibiting intermediate growth in
maximal sum-free sets, arXiv:2509.19248v2 (2026).

\bibitem{Furedi}
Z. F\"uredi, The number of maximal independent sets in connected graphs,
J. Graph Theory 11 (1987) 463--470.

\bibitem{Griggs}
J.R. Griggs, C.M. Grinstead, D.R. Guichard, The number of maximal
independent sets in a connected graph, Discrete Math. 68 (1988) 211--220.

\bibitem{Gu}
X. Gu, H. Deng, Y. Tian, J. Tu, Maximizing the number of maximal
independent sets in graphs with a given matching number,
Discrete Appl. Math. 382 (2026) 368--382.

\bibitem{Hoang}
D.T. Hoang, T.N. Trung, Coverings, matchings and the number of maximal
independent sets of graphs, Australas. J. Combin. 73 (2019) 424--431.

\bibitem{HT}
M. Hujter, Z. Tuza, The number of maximal independent sets in triangle-free
graphs, SIAM J. Discrete Math. 6 (1993) 284--288.

\bibitem{KP}
J. Kahn, J. Park, Stability for maximal independent sets,
Electron. J. Combin. 27 (2020) P1.59.

\bibitem{Liu}
J. Liu, Maximal and Maximum Independent Sets in Graphs,
Ph.D. thesis, Western Michigan University, 1992.

\bibitem{LP}
L. Lov\'asz, M.D. Plummer, Matching Theory, North-Holland, Amsterdam, 1986.

\bibitem{Miller}
R.E. Miller, D.E. Muller, A problem of maximum consistent subsets,
IBM Research Report RC-240, Thomas J. Watson Research Center, 1960.

\bibitem{MoonMoser}
J.W. Moon, L. Moser, On cliques in graphs, Israel J. Math. 3 (1965) 23--28.

\bibitem{PP}
C. Palmer, B. Patk\'os, On the number of maximal independent sets:
From Moon--Moser to Hujter--Tuza, J. Graph Theory 104 (2023) 440--445.

\bibitem{Shi}
Y. Shi, J. Tu, Z. Wang, Maximal independent sets in graphs with a given
matching number, Discrete Math. 349 (2026) 114880.
\end{thebibliography}
\end{document}